\documentclass[12pt,notitlepage]{amsart}
\usepackage[T1]{fontenc}
\usepackage[utf8]{inputenc}
\usepackage{lmodern}
\usepackage{amsmath,amssymb,amsthm,mathtools}
\usepackage[margin=1in]{geometry}
\usepackage{graphicx}
\usepackage{subcaption}
\usepackage{booktabs}
\usepackage{enumitem}
\usepackage[hidelinks]{hyperref}
\usepackage[nameinlink,noabbrev]{cleveref}
\usepackage{float}
\newtheorem{theorem}{Theorem}
\newtheorem{proposition}{Proposition}
\newtheorem{lemma}{Lemma}

\theoremstyle{definition}
\newtheorem{definition}{Definition}
\theoremstyle{remark}

\DeclareMathOperator{\coker}{coker}
\DeclareMathOperator{\im}{im}
\DeclareMathOperator{\SNF}{SNF}
\newcommand{\Z}{\mathbb Z}
\newcommand{\K}{\mathcal K}
\numberwithin{equation}{section}
\allowdisplaybreaks[1]
\begin{document}
\title{Critical Groups of Signed $2$-Subdivided Wheels}
\date{}

\author{Ryota Inagaki}
\address{Department of Mathematics, Massachusetts Institute of Technology, 77 Massachusetts Avenue, Room 2-390D, Cambridge, Massachusetts 02139 USA}
\email{inaga270@mit.edu}

\author{Haochen Sun}
\address{The Experimental High School Attached to Beijing Normal University, No. 14 Erlong Road, Xicheng District, Beijing 100032, China}
\email{sirius\_\_\_@outlook.com}

\begin{abstract}
We determine the critical group of every signing of a $2$-subdivided wheel with the hub chosen as sink. The group depends only on the product of the rim-edge signs. We give a complete integral reduction of the reduced signed Laplacian to a two-generator presentation and compute its Smith normal form using two sequences satisfying a Pell-type identity. For a positive rim-sign product, this recovers Raza's classification and rewrites its invariant factors in a common sequence notation. For a negative rim-sign product, the invariant factors are equal when the number of spokes is even, and their ratio is six when it is odd.
\end{abstract}
\maketitle
\renewcommand{\thefootnote}{\fnsymbol{footnote}} 

\footnotetext{\emph{2020 Mathematics Subject Classification}:  05C22, 05C50, 20K01}

\footnotetext{\emph{Key words and phrases: }  Critical groups, subdivided wheels, signed graphs} 

\section{Introduction}\label{sec:introduction}

\subsection{Critical groups and signed graphs}
Let $G$ be a finite connected graph with a distinguished vertex $q$, called
the sink. Its reduced Laplacian $L_{G,q}$ is obtained by deleting the row
and column indexed by $q$ from its Laplacian matrix. The critical group is
\[
    \K(G)=\Z^{|V(G)|-1}/\im L_{G}.
\]
For unsigned graphs this finite abelian group is independent, up to
isomorphism, of the chosen sink. Its order is the number of spanning
trees, by the Matrix-Tree Theorem. It also describes the algebraic
structure of recurrent configurations in the abelian sandpile model;
see Biggs~\cite{NLBiggs} and Klivans~\cite{Jklivans}.

A signed graph $G_\phi$ is a graph whose edges receive signs in
$\{+1,-1\}$. These graphs were studied extensively by Zaslavsky \cite{MR676405}. The reduced Laplacian matrix $L_{G_\phi}$ of the signed graph $G_{\phi}$ is obtained by taking the signed graph Laplacian and deleting the row
and column indexed by $q$. In this paper, we use the sink-dependent critical group of Cho et al.~\cite{MatthewCho}, namely the cokernel of the reduced signed
Laplacian $$\mathcal{K}(G_{\phi}) = \mathbb{Z}^{|V(G)|-1}/\mbox{im} L_{G_{\phi}}.$$ Its diagonal entries are ordinary vertex degrees, and its
off-diagonal entries are the negatives of the corresponding edge signs.
The sink remains fixed throughout this paper. In particular, signs on
edges incident to the sink do not affect this reduced matrix.

Critical groups have been found for many unsigned graphs (see \cite{NLBiggs, ZahidRaza, ZahidRaza-2, ThomasSelig}). 
Cho et al.~\cite{MatthewCho} developed signed chip-firing and computed
signed families that include cycles and wheels; aside from that paper, critical groups of signed graphs have not been extensively studied. This motivates further study of critical groups of signed graphs. Here we determine the
critical group of a signed $2$-subdivided wheel graph.

\subsection{The graph and the main result}

Let $W_n$ be the wheel graph with hub $q$ and rim vertices $v_1, v_2, \dots, v_n$; $W_n$ is the graph obtained from taking the cycle $v_1v_2\dots v_n$ by adding an edge $v_iq$ connecting each vertex in the cycle to $q$. The \textit{subdivided wheel graph} $\widehat{W}_{2,n}$ is obtained from $W_{2n}$ by removing the alternate spokes, leaving only the spokes incident to the odd-indexed rim vertices $v_1, v_3, v_5, \dots, v_{2n-1}$.

\begin{figure}[H]
    \centering
    \includegraphics[width = 0.25\textwidth]{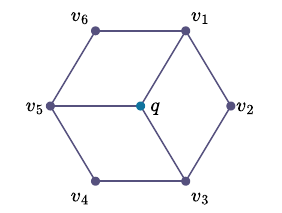}
    \caption{The $2$-Subdivided Wheel}
    \label{fig:UnsignedSubdividedWheel}
\end{figure}


The rim vertices have alternating degrees $3$ and $2$. For $n\geq3$, this is obtained from a wheel with $n$ rim vertices by subdividing every rim edge once. The hub $q$ is always the sink, and we abbreviate $\K((\widehat W_{2n})_\phi)$ to $\K((\widehat W_{2n})_\phi)$.

Write
\[
    \varepsilon_{\phi}=\prod_{i=1}^{2n}\phi(v_iv_{i+1})\in\{+1,-1\},
    \qquad v_{2n+1}=v_1.
\]
We call the rim \emph{balanced} if $\varepsilon_{\phi}=+1$ and
\emph{unbalanced} if $\varepsilon_{\phi}=-1$. This terminology refers only to
the rim, not to every cycle in the full signed graph. Define integer
sequences by
\begin{equation}\label{eq:sequence-definition}
\begin{gathered}
u_0=0,\quad u_1=1,\qquad w_0=1,\quad w_1=2,\\
u_{j+2}=4u_{j+1}-u_j,\qquad w_{j+2}=4w_{j+1}-w_j
\quad(j\geq0).
\end{gathered}
\end{equation}

\begin{theorem}[Complete classification]\label{thm:mainresult}
For every $n\geq2$ and every signing $\phi$,
\begin{equation}\label{eq:main-classification}
\K((\widehat W_{2n})_\phi)\cong
\begin{cases}
\Z_{3u_k+w_k}\oplus\Z_{2(3u_k+w_k)},
    & n=2k+1,\quad\varepsilon_{\phi}=+1,\\[2pt]
\Z_{2u_k}\oplus\Z_{6u_k},
    & n=2k,\quad\varepsilon_{\phi}=+1,\\[2pt]
\Z_{u_k+w_k}\oplus\Z_{6(u_k+w_k)},
    & n=2k+1,\quad\varepsilon_{\phi}=-1,\\[2pt]
\Z_{2w_k}\oplus\Z_{2w_k},
    & n=2k,\quad\varepsilon_{\phi}=-1.
\end{cases}
\end{equation} 
Here $\Z_m=\Z/m\Z$. In each case the first displayed order divides
the second, so these are invariant-factor decompositions.
\end{theorem}

The balanced cases are Raza's results~\cite[Theorems 4.1 and 4.2]{ZahidRaza}
in the notation of \eqref{eq:sequence-definition}. We prove that
conversion, and give an independent Smith-form computation, in
\Cref{sec:balanced}. The unbalanced cases were established in
\Cref{thm:unbalanced}. The proof of \Cref{thm:mainresult} appears at
the end of \Cref{sec:unbalanced}.

\subsection{Outline}
\Cref{sec:prelim} proves the switching, Smith-form, and sequence facts
needed in the computation, then derives a two-generator presentation
valid for both rim signs. \Cref{sec:balanced} treats the balanced case
and its relation to Raza's notation. \Cref{sec:unbalanced} gives the
unbalanced computation, including the generator sequences and boundary
relations, and completes the classification.

\section{Preliminaries}\label{sec:prelim}

\subsection{Reduced signed Laplacians and switching}
All graphs considered here are finite, connected, and simple.

\begin{definition}[Signed Graphs]
A signed graph \(G_\phi\) is a graph \(G=(V,E)\) together with a function \(\varphi\) that assigns each edge a positive or negative sign. We write \(|G|\) for the signed graph obtained by giving every edge of \(G\) a positive sign.
\end{definition}

Throughout, we assume that each graph is connected, and we consider one vertex of each graph as the sink, and all edges incident to the sink are left unsigned. 

Numerous definitions of critical group have been proposed (e.g., the definition from Reiner and Tseng \cite{VictorReiner} and the definition from Iga, Klivans, Kostiuk, and Yuen \cite{IGA2023102450}). In this paper, we use the definition from \cite{MatthewCho}. 

\begin{definition}[Reduced signed Laplacian and critical group]
Let $G_\phi$ be a signed graph with sink $q$ and nonsink vertices $v_1,\ldots,v_N$.
Its reduced signed Laplacian is the integer matrix
\[
(L_{G_\phi})_{ij}=
\begin{cases}
\deg_G(v_i),&i=j,\\
-\phi(v_iv_j),&i\ne j\text{ and }v_iv_j\in E(G),\\
0,&\text{otherwise}.
\end{cases}
\]
Its critical group is $\K(G_\phi,q)=\coker\left(L_{G_\phi}\right)
=\Z^N/L_{G_\phi}\Z^N$.
\end{definition}

\begin{lemma}\label{lem:positive-definite}
The reduced signed Laplacian of a connected signed graph with sink $q$ is positive
definite. Consequently its critical group is finite.
\end{lemma}
\begin{proof}
For $z\in\mathbb R^N$, extend $z$ by $z_q=0$. Direct expansion gives
\[
 z^{\mathsf T}L_{G_\phi}z
 =\sum_{\substack{v_iv_j\in E(G)\\v_i,v_j\ne q}}
       (z_i-\phi(v_iv_j)z_j)^2
   +\sum_{v_iq\in E(G)}z_i^2.
\]
If this sum is zero, every vertex adjacent to $q$ has value zero, and
the first set of equalities propagates zero along every path from $q$.
Connectivity therefore implies $z=0$. Thus the matrix is nonsingular,
and its image is a full-rank sublattice of $\Z^N$, of finite index.
\end{proof}

\begin{definition}[Switching away from the sink]
Switching vertex $v_i$ = for each $j$ such that $v_iv_j$ is an edge, change sign of $v_iv_j$ to $-\phi(v_iv_j)$.

Signed graphs $G_{\phi}$ and $G_{\psi}$ are switching equivalent if one can obtain  $G_{\phi}$ from $G_{\psi}$ by performing a finite sequence of vertex switchings on $G_{\psi}$.

Signs of sink edges may be kept fixed, since they do not enter the off-diagonal part of the reduced Laplacian.
\end{definition}

\begin{lemma}[{\cite[Lemma 4.2]{MatthewCho}}] \label{lem:switching-invariance} Let $G_{\phi}$ and $G_{\psi}$ be two signed graphs with sink $q$.
If $G_\phi\setminus\{q\}$ and $G_\psi\setminus\{q\}$ are switching
equivalent, then $\K(G_\phi)\cong\K(G_\psi)$.
\end{lemma}

\begin{proposition}[The two rim-sign classes]\label{prop:switching-classes}
Two signings of the rim of $\widehat W_{2n}$ are switching equivalent
if and only if they have the same rim-sign product. Each is equivalent
to a signing with all rim edges positive except possibly $v_{2n}v_1$,
whose sign is $\varepsilon$.
\end{proposition}

\begin{proof}
    Switching at a rim vertex $v_i$ changes the signs of exactly two incident rim edges $v_{i-1}v_i$ and $v_iv_{i+1}$, hence preserve the product of all rim signs. Given a signing $\phi$, since switching preserves the product, every signing is switching equivalent to the signing with all rim edges positive except possibly $v_{2n}v_1$, whose signing is $\varepsilon_\phi$.

    Conversely, suppose two signings $\phi$ and $\psi$ have the same rim-sign product $\varepsilon$. By the above, $\phi$ is switching equivalent to the canonical representative with signs $(+,+,\ldots,+,\varepsilon)$ on edges $(v_1v_2, v_2v_3, \ldots, v_{2n}v_1)$, and $\psi$ is switching equivalent to the same representative. Since switching equivalence is transitive, $\phi$ and $\psi$ are switching equivalent.
\end{proof}

By \Cref{lem:switching-invariance} and \Cref{prop:switching-classes}, we may use
this representative throughout. Arbitrary signs on spokes do not
produce additional critical groups with the hub fixed as sink.

\begin{figure}[tbp]
\centering
\begin{subfigure}[b]{0.46\textwidth}
\centering
\includegraphics[width=0.78\textwidth]{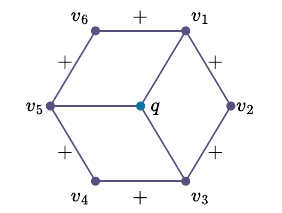}
\caption{Balanced rim: $\varepsilon=+1$.}
\end{subfigure}\hfill
\begin{subfigure}[b]{0.46\textwidth}
\centering
\includegraphics[width=0.78\textwidth]{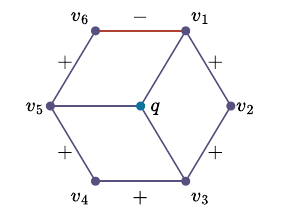}
\caption{Unbalanced rim: $\varepsilon=-1$.}
\end{subfigure}
\caption{Representatives of the two rim-sign classes for $n=3$, with
the hub $q$ as sink. Unmarked spokes may have arbitrary signs.}
\label{fig:switching-classes}
\end{figure}

\subsection{Smith normal form}
An integer matrix is \emph{unimodular} if its determinant is $\pm1$.
The Smith normal form theorem states that an integer matrix can be
diagonalized by unimodular row and column operations, with positive
nonzero entries $d_1\mid\cdots\mid d_r$ followed by zeros; see
Newman~\cite{MorrisNewman} or Stanley~\cite{RichardStanley}.

\begin{lemma}[{\cite[pp.26-28]{MorrisNewman}}]\label{lem:determinantal-divisors}
For an integer matrix $A$ of rank $r$, let $D_i(A)$ be the positive
greatest common divisor
of its $i\times i$ minors, and set $D_0(A)=1$.
If its nonzero Smith entries are $d_1,\ldots,d_r$, then
$D_i(A)=d_1\cdots d_i$, so $d_i=D_i(A)/D_{i-1}(A)$.
\end{lemma}

\begin{lemma}[{\cite[Theorems 2.3 and 2.4]{RichardStanley}}]\label{lem:smith-cokernel}
If a nonsingular integer matrix $A$ has Smith entries $d_1,\ldots,d_N$,
then its cokernel is $\bigoplus_{i=1}^N\Z_{d_i}$ and has order
$|\det A|$. In particular, for a nonsingular $2\times2$ matrix $A$,
\[
 \SNF(A)=\operatorname{diag}(d_1,d_2),\qquad
 d_1=\gcd\{A_{ij}\},\qquad d_2=\frac{|\det A|}{d_1}.
\]
\end{lemma}

\subsection{The sequences \texorpdfstring{$u_j$ and $w_j$}{u and w}}
\begin{proposition}[Closed forms and addition formulas]\label{prop:closed-forms}
Let $\alpha=2+\sqrt3$ and $\beta=2-\sqrt3$. For $j\geq0$,
\begin{equation}\label{eq:closed-forms}
u_j=\frac{\alpha^j-\beta^j}{2\sqrt3},\qquad
w_j=\frac{\alpha^j+\beta^j}{2}.
\end{equation}
For $a,b\geq0$,
\begin{equation}\label{eq:addition}
u_{a+b}=u_aw_b+w_au_b,\qquad
w_{a+b}=w_aw_b+3u_au_b.
\end{equation}
In particular,

\begin{equation}\label{eq:first-order}
u_{j+1}=2u_j+w_j,\qquad w_{j+1}=3u_j+2w_j.
\end{equation}
\end{proposition}
\begin{proof}
The numbers $\alpha,\beta$ solve $t^2-4t+1=0$. Each expression in
\eqref{eq:closed-forms} satisfies the defining recurrence and its two
initial conditions, so recurrence uniqueness proves the formulas.
They give $w_j+u_j\sqrt3=\alpha^j$ and
$w_j-u_j\sqrt3=\beta^j$. Multiplying the formulas for $a$ and $b$
and adding or subtracting the conjugate equalities yields
\eqref{eq:addition}. Taking $b=1$ gives \eqref{eq:first-order}.
\end{proof}

\begin{lemma}[Pell, parity, and coprimality identities]\label{lem:pell-gcd}
For $j\geq0$,
\begin{gather}
w_j^2-3u_j^2=1,\qquad \gcd(u_j,w_j)=1,\qquad 3\nmid w_j,
\label{eq:pell}\\
u_j+w_j\text{ is odd},\qquad
\gcd(u_j+w_j,3u_j+w_j)=1,\label{eq:gcd-simple}\\
\gcd\bigl(3(u_j+w_j),3u_j+w_j\bigr)=1.
\label{eq:gcd-three}
\end{gather}
\end{lemma}
\begin{proof}
Since $\alpha\beta=1$, multiplication of the conjugate expressions
in \Cref{prop:closed-forms} gives $w_j^2-3u_j^2=1$. A common divisor
of $u_j,w_j$ must therefore divide $1$. Reducing the same identity
modulo $3$ gives $w_j^2\equiv1\pmod3$, so $3\nmid w_j$.
Modulo $2$, the identity gives $w_j+u_j\equiv1\pmod2$.

Set $s=u_j+w_j$ and $t=3u_j+w_j$. Both are odd. A common divisor
of $s,t$ divides $t-s=2u_j$; because it is odd it divides $u_j$,
and hence also $w_j$. Thus $\gcd(s,t)=1$. Finally $t\equiv w_j$
modulo $3$, so $3\nmid t$; together these facts give
$\gcd(3s,t)=1$.
\end{proof}

\begin{lemma}[Doubling and odd-index identities]\label{lem:doubling}
For $j\geq0$, set $s_j=u_j+w_j$ and $t_j=3u_j+w_j$. Then
\begin{align}
u_{2j}&=2u_jw_j,&
w_{2j}-1&=6u_j^2,& w_{2j}+1&=2w_j^2,
\label{eq:even-identities}\\
u_{2j+1}&=s_jt_j,&
w_{2j+1}-1&=t_j^2,&w_{2j+1}+1&=3s_j^2.
\label{eq:odd-identities}
\end{align}
\end{lemma}
\begin{proof}
Taking $a=b=j$ in \eqref{eq:addition} gives
$u_{2j}=2u_jw_j$ and $w_{2j}=w_j^2+3u_j^2$.
The Pell identity gives both remaining even-index formulas.
Using \eqref{eq:first-order} next gives
\[
u_{2j+1}=4u_jw_j+w_j^2+3u_j^2
        =(u_j+w_j)(3u_j+w_j),
\]
and $w_{2j+1}=6u_jw_j+2w_j^2+6u_j^2$. Adding or subtracting
$1=w_j^2-3u_j^2$ in this last expression gives respectively
$3(u_j+w_j)^2$ and $(3u_j+w_j)^2$.
\end{proof}

\subsection{An integral two-generator presentation}\label{subsec:presentation}
Use the representative of \Cref{prop:switching-classes}, and write
$x_i=e_i+\im L$ for the standard generators of $\coker L$, where
$L=L_{(\widehat W_{2n})_\phi,q}$. Its diagonal entries are $3$ for
odd $i$ and $2$ for even $i$, its consecutive off-diagonal entries are
$-1$, and $L_{1,2n}=L_{2n,1}=-\varepsilon$.

\begin{lemma}[Defining relations]\label{lem:defining-relations}
The generators $x_1,\ldots,x_{2n}$ have the complete defining relations
\begin{align}
3x_1-x_2-\varepsilon x_{2n}&=0,\label{eq:first-boundary}\\
d_ix_i-x_{i-1}-x_{i+1}&=0\quad(2\leq i\leq2n-1),
\label{eq:interior}\\
2x_{2n}-x_{2n-1}-\varepsilon x_1&=0,\label{eq:last-boundary}
\end{align}
where $d_i=3$ for odd $i$ and $d_i=2$ for even $i$.
\end{lemma}
\begin{proof}
The subgroup $L\Z^{2n}$ is generated by the columns $Le_i$.
Reading the coefficients of each column of the symmetric matrix $L$
gives exactly the displayed relations. Since these columns generate
the entire image, there are no additional defining relations.
\end{proof}

\begin{proposition}[Two-generator relation matrix]\label{prop:presentation}
Let
\[
M=\begin{pmatrix}-1&2\\-3&5\end{pmatrix},\qquad
S_n^{(\varepsilon)}=(M^n-\varepsilon I)^{\mathsf T}
=\begin{pmatrix}
w_n-3u_n-\varepsilon&-3u_n\\
2u_n&w_n+3u_n-\varepsilon
\end{pmatrix}.
\]
Then
\begin{equation}\label{eq:presentation}
\K((\widehat W_{2n})_\phi)\cong\coker S_n^{(\varepsilon)}.
\end{equation}
More precisely, $L$ is integrally equivalent to
$I_{2n-2}\oplus S_n^{(\varepsilon)}$.
\end{proposition}
\begin{proof}
The interior relations successively express
$x_{i+1}=d_ix_i-x_{i-1}$. The coefficient of the eliminated generator
is $-1$ each time, so these eliminations are reversible over $\Z$.
Grouping two steps gives
\[
\begin{pmatrix}x_{2j+1}\\x_{2j+2}\end{pmatrix}
=M\begin{pmatrix}x_{2j-1}\\x_{2j}\end{pmatrix}.
\]
For the final step define the formal expressions
$y=x_{2n+1}=2x_{2n}-x_{2n-1}$ and
$z=x_{2n+2}=3y-x_{2n}$. Let $B_1,B_2$ be the left sides of
\eqref{eq:first-boundary} and \eqref{eq:last-boundary}. Then
\[
y-\varepsilon x_1=B_2,\qquad
z-\varepsilon x_2=\varepsilon B_1+3B_2.
\]
The change from $(B_1,B_2)$ to these two expressions has matrix
$\left(\begin{smallmatrix}0&1\\\varepsilon&3\end{smallmatrix}\right)$,
whose determinant is $-\varepsilon=\pm1$. Thus precisely the two
relations $(M^n-\varepsilon I)(x_1,x_2)^{\mathsf T}=0$ remain,
with exactly the same integral relation subgroup. Their coefficient
vectors must be columns of a cokernel presentation, which explains the
transpose in $S_n^{(\varepsilon)}$.

To compute $M^n$, set $Q=M-2I$. Direct multiplication gives
$Q^2=3I$. Starting with $M^0=I=w_0I+u_0Q$, multiplication by
$M=2I+Q$ and \eqref{eq:first-order} show inductively that
\[
M^n=w_nI+u_nQ
=\begin{pmatrix}w_n-3u_n&2u_n\\-3u_n&w_n+3u_n\end{pmatrix}.
\]
This gives the stated matrix. Each generator elimination corresponds
to a unimodular row and column reduction at a unit entry; the final
relation change is also unimodular, as shown above. The eliminated
unit entries yield $I_{2n-2}$, proving the final assertion.
\end{proof}

\begin{lemma}[Smith data for both rim signs]\label{lem:unified-smith}
For $\varepsilon\in\{+1,-1\}$ and $n\geq2$, put
$g_n^{(\varepsilon)}=\gcd(u_n,w_n-\varepsilon)$. Then
\begin{equation}\label{eq:unified-smith}
\SNF(S_n^{(\varepsilon)})=
\operatorname{diag}\left(g_n^{(\varepsilon)},
       \frac{2(w_n-\varepsilon)}{g_n^{(\varepsilon)}}\right).
\end{equation}
\end{lemma}
\begin{proof}
The $\gcd$ of the entries of $S_n^{(\varepsilon)}$ is
$\gcd(u_n,w_n-\varepsilon)$: every common divisor divides
$2u_n$ and $3u_n$, hence $u_n$, and the diagonal entries then give
$w_n-\varepsilon$. The converse follows directly from the entries.
The determinant, using \eqref{eq:pell}, is
\[
(w_n-\varepsilon)^2-9u_n^2+6u_n^2
=w_n^2-3u_n^2-2\varepsilon w_n+1
=2(1-\varepsilon w_n).
\]
For $n\geq2$, $w_n>1$ by \eqref{eq:first-order}, so its absolute
value is $2(w_n-\varepsilon)>0$. Now apply
\Cref{lem:smith-cokernel}.
\end{proof}

\section{Critical Groups of Rim-Balanced Signed \texorpdfstring{$2$}{2}-Subdivided Wheels}
\label{sec:balanced}

\begin{lemma}[Reduction to the unsigned wheel]\label{lem:balanced-reduction}
If the rim-sign product is $\varepsilon=+1$, then
\[
\K((\widehat W_{2n})_\phi)\cong\K(\widehat W_{2n}).
\]
\end{lemma}
\begin{proof}
By \Cref{prop:switching-classes}, switching on the rim makes all its
edges positive. By \Cref{lem:switching-invariance}, this preserves
the critical group. The switched reduced signed Laplacian equals the
ordinary reduced Laplacian of $\widehat W_{2n}$: all nonsink edges
are positive, and the signs on the sink spokes do not affect either
its diagonal or its off-diagonal entries. Taking cokernels proves the
isomorphism.
\end{proof}

\subsection{Raza's result and its sequence conversion}
Raza~\cite[Theorems 4.1 and 4.2]{ZahidRaza} determines the unsigned
critical group as
\begin{equation}\label{eq:raza-original}
\K(\widehat W_{2n})\cong
\begin{cases}
\Z_{a_{n+1}}\oplus\Z_{2a_{n+1}},&n\text{ odd},\\
\Z_{a_{n+1}}\oplus\Z_{3a_{n+1}},&n\text{ even},
\end{cases}
\end{equation}
where
\[
a_1=0,\quad a_2=1,\quad a_3=2,\quad a_4=5,\qquad
 a_i=4a_{i-2}-a_{i-4}\quad(i\geq5).
\]
We next express these factors in the sequences used throughout this
paper, then independently prove the resulting group formula.

\begin{lemma}[Conversion of Raza's sequence]\label{lem:raza-conversion}
For every $j\geq0$,
\begin{equation}\label{eq:raza-conversion}
 a_{2j+1}=2u_j,\qquad a_{2j+2}=3u_j+w_j.
\end{equation}
\end{lemma}
\begin{proof}
The odd and even subsequences of $(a_i)$ both satisfy
$t_{j+2}=4t_{j+1}-t_j$. The initial pair for the odd subsequence is
$(a_1,a_3)=(0,2)=(2u_0,2u_1)$. The initial pair for the even
subsequence is $(a_2,a_4)=(1,5)=(3u_0+w_0,3u_1+w_1)$.
The expressions $2u_j$ and $3u_j+w_j$ satisfy the same recurrence.
Uniqueness for a second-order recurrence proves both identities.
\end{proof}

\begin{proposition}[Balanced classification in $u_j,w_j$ notation]
\label{prop:balanced}
For $n\geq2$ and $\varepsilon=+1$,
\begin{equation}\label{eq:balanced-result}
\K((\widehat W_{2n})_\phi)\cong
\begin{cases}
\Z_{3u_k+w_k}\oplus\Z_{2(3u_k+w_k)},& n=2k+1,\\[2pt]
\Z_{2u_k}\oplus\Z_{6u_k},& n=2k.
\end{cases}
\end{equation}
\end{proposition}
\begin{proof}
First, \eqref{eq:raza-conversion} gives $a_{n+1}=3u_k+w_k$ for
$n=2k+1$ and $a_{n+1}=2u_k$ for $n=2k$. Substitution in
\eqref{eq:raza-original}, together with
\Cref{lem:balanced-reduction}, yields \eqref{eq:balanced-result}.

For completeness, the following Smith computation proves the result
without relying on the proof of \eqref{eq:raza-original}. By
\Cref{prop:presentation,lem:unified-smith}, the first invariant factor
is $g=\gcd(u_n,w_n-1)$ and the product of the two factors is
$2(w_n-1)$.

If $n=2k+1$, set $s=u_k+w_k$ and $t=3u_k+w_k$.
\Cref{lem:doubling,lem:pell-gcd} gives
\[
 u_n=st,\qquad w_n-1=t^2,\qquad \gcd(s,t)=1.
\]
Thus $g=\gcd(st,t^2)=t$, and the second factor is
$2t^2/t=2t$.

If $n=2k$, \Cref{lem:doubling} gives
$u_n=2u_kw_k$ and $w_n-1=6u_k^2$. Hence
\[
 g=\gcd(2u_kw_k,6u_k^2)
   =2u_k\gcd(w_k,3u_k)=2u_k,
\]
since $\gcd(u_k,w_k)=1$ and $3\nmid w_k$ by
\Cref{lem:pell-gcd}. The second factor is
$12u_k^2/(2u_k)=6u_k$. These computations prove both cases.
\end{proof}

\section{Critical Groups of Rim-Unbalanced Signed \texorpdfstring{$2$}{2}-Subdivided Wheels}
\label{sec:unbalanced}

Assume $\varepsilon=-1$. By \Cref{prop:switching-classes}, we may
choose $v_{2n}v_1$ as the unique negative rim edge. We first make the
original generator recurrence explicit, then compute the invariant
factors and prove \Cref{thm:unbalanced}.

\subsection{Generator recurrences and the boundary matrix}
\begin{lemma}[A recurrence without parity cases]\label{lem:four-step}
The interior relations imply
\[
 x_i=4x_{i-2}-x_{i-4}\qquad(5\leq i\leq2n).
\]
\end{lemma}
\begin{proof}
If $i$ is odd, the three relevant interior relations are
\[
 x_i+x_{i-2}=2x_{i-1},\quad
 x_{i-1}+x_{i-3}=3x_{i-2},\quad
 x_{i-2}+x_{i-4}=2x_{i-3}.
\]
Adding the first and third and using the second gives
$x_i+2x_{i-2}+x_{i-4}=2(3x_{i-2})=6x_{i-2}$.
If $i$ is even, the corresponding three relations have coefficients
$3,2,3$, so their first and third sum gives
$x_i+2x_{i-2}+x_{i-4}=3(2x_{i-2})=6x_{i-2}$.
Rearranging proves the recurrence in both cases.
\end{proof}

Define auxiliary sequences, indexed from zero, by
\begin{equation}\label{eq:auxiliary-definition}
\begin{gathered}
(a'_0,a'_1,a'_2,a'_3)=(-1,0,1,2),\\
(b'_0,b'_1,b'_2,b'_3)=(-3,-1,0,1),\\
a'_i=4a'_{i-2}-a'_{i-4},\qquad
b'_i=4b'_{i-2}-b'_{i-4}\quad(i\geq4).
\end{gathered}
\end{equation}
In particular, $a'_4=5$ and $b'_4=3$. This last value agrees with
$x_4=5x_2-3x_1$; the value $b_4=2$ printed in
\cite[Lemma 3.1]{ZahidRaza} is a typographical error.

\begin{lemma}[Cokernel parameterization]\label{lem:parameterization}
For $1\leq i\leq2n$,
\begin{equation}\label{eq:parameterization}
 x_i=a'_i x_2-b'_i x_1.
\end{equation}
The interior relations alone eliminate $x_3,\ldots,x_{2n}$ in this
way, leaving exactly the two boundary relations.
\end{lemma}
\begin{proof}
The formula for $i=1,2$ follows from the initial values. The interior
relations at $v_2,v_3$ give
\[
 x_3=2x_2-x_1,\qquad x_4=3x_3-x_2=5x_2-3x_1,
\]
which prove the next two cases. For $i\geq5$, apply
\Cref{lem:four-step} and induction:
\[
\begin{aligned}
x_i&=4(a'_{i-2}x_2-b'_{i-2}x_1)
       -(a'_{i-4}x_2-b'_{i-4}x_1)\\
   &=(4a'_{i-2}-a'_{i-4})x_2
       -(4b'_{i-2}-b'_{i-4})x_1
    =a'_ix_2-b'_ix_1.
\end{aligned}
\]
For the final assertion, use each interior relation in its original
form $x_{i+1}=d_ix_i-x_{i-1}$. It removes one generator with a unit
coefficient and adds no relation among $x_1,x_2$. After all $2n-2$
such eliminations, only the first and last boundary relations remain.
\end{proof}

\begin{lemma}[Auxiliary sequences in $u_j,w_j$ notation]
\label{lem:auxiliary-conversion}
For every $j\geq0$,
\begin{align}
a'_{2j}&=3u_j-w_j,& a'_{2j+1}&=2u_j,
\label{eq:aux-a}\\
b'_{2j}&=6u_j-3w_j,& b'_{2j+1}&=3u_j-w_j.
\label{eq:aux-b}
\end{align}
\end{lemma}
\begin{proof}
Each of the four subsequences on the left satisfies
$t_{j+2}=4t_{j+1}-t_j$, as does the corresponding expression on the
right. Their initial pairs, for $j=0,1$, are respectively
\[
 (-1,1),\quad(0,2),\quad(-3,0),\quad(-1,1),
\]
by \eqref{eq:auxiliary-definition} and
\eqref{eq:sequence-definition}. Recurrence uniqueness proves all four
formulas. Equivalently, for the even terms with $j\geq1$,
\eqref{eq:first-order} gives
$a'_{2j}=3u_{j-1}+w_{j-1}$ and $b'_{2j}=3u_{j-1}$.
\end{proof}

\begin{proposition}[Explicit boundary relation matrix]
\label{prop:boundary-matrix}
In the unbalanced case the critical group is the cokernel of
\begin{equation}\label{eq:boundary-matrix}
R_n=
\begin{pmatrix}
 1-2b'_{2n}+b'_{2n-1}&3-b'_{2n}\\
 2a'_{2n}-a'_{2n-1}&a'_{2n}-1
\end{pmatrix}
=
\begin{pmatrix}
 -3u_n+w_n+1&-6u_n+3w_n+3\\
 2u_n&3u_n-w_n-1
\end{pmatrix}.
\end{equation}
Moreover, $\det R_n=-2(w_n+1)$ and the gcd of its entries is
$\gcd(u_n,w_n+1)$.
\end{proposition}
\begin{proof}
For $\varepsilon=-1$, the unused boundary relations are
\[
3x_1-x_2+x_{2n}=0,\qquad
x_1+2x_{2n}-x_{2n-1}=0.
\]
With generators ordered as $(x_1,x_2)$, substitute
\eqref{eq:parameterization} and list the last boundary relation first.
The two relation vectors form the columns of the first matrix in
\eqref{eq:boundary-matrix}. In particular, using a row presentation
instead would require its transpose for the cokernel convention.
To obtain the second matrix, use \Cref{lem:auxiliary-conversion}.
The odd-index expressions there and \eqref{eq:first-order} give
\[
 a'_{2n-1}=4u_n-2w_n,\qquad
 b'_{2n-1}=9u_n-5w_n.
\]
Consequently,
\begin{align*}
 2a'_{2n}-a'_{2n-1}&=2u_n,\\
 a'_{2n}-1&=3u_n-w_n-1,\\
 1-2b'_{2n}+b'_{2n-1}&=-3u_n+w_n+1,\\
 3-b'_{2n}&=-6u_n+3w_n+3,
\end{align*}
which proves the matrix formula.

Write $u=u_n,w=w_n$. Its determinant is
\[
\begin{aligned}
 \det R_n
 &=2u(6u-3w-3)-(3u-w-1)^2\\
 &=3u^2-w^2-2w-1=-2(w+1),
\end{aligned}
\]
by $w^2-3u^2=1$. For its entry gcd, let $c=3u-w-1$.
The entries, up to signs, are $2u,c,3c-3u$.
Thus
\[
\gcd\{(R_n)_{ij}\}
 =\gcd(2u,c,3u)
 =\gcd(u,c)
 =\gcd(u,w+1).
\]
This also directly verifies the Smith data of
\Cref{lem:unified-smith} when $\varepsilon=-1$.
\end{proof}

\subsection{The invariant factors}
\begin{lemma}[The unbalanced gcd]\label{lem:unbalanced-gcd}
For $n\geq2$,
\[
 \gcd(u_n,w_n+1)=
 \begin{cases}
 u_k+w_k,&n=2k+1,\\
 2w_k,&n=2k.
 \end{cases}
\]
\end{lemma}
\begin{proof}
If $n=2k+1$, put $s=u_k+w_k$ and $t=3u_k+w_k$.
By \Cref{lem:doubling,lem:pell-gcd},
\[
 \gcd(u_n,w_n+1)=\gcd(st,3s^2)
 =s\gcd(t,3s)=s.
\]
If $n=2k$, the same lemmas give
\[
 \gcd(u_n,w_n+1)=\gcd(2u_kw_k,2w_k^2)
 =2w_k\gcd(u_k,w_k)=2w_k.
\]
These exhaust the two possible parities.
\end{proof}

\begin{theorem}[Critical group of the rim-unbalanced wheel]
\label{thm:unbalanced}
Let $n\geq2$, let the hub be the sink, and suppose the rim-sign
product is $\varepsilon=-1$. Then
\begin{equation}\label{eq:unbalanced-result}
\K((\widehat W_{2n})_\phi)\cong
\begin{cases}
\Z_{u_k+w_k}\oplus\Z_{6(u_k+w_k)},&n=2k+1,\\[2pt]
\Z_{2w_k}\oplus\Z_{2w_k},&n=2k.
\end{cases}
\end{equation}
Equivalently, the full reduced Laplacian has $2n-2$ unit Smith entries
followed by the two displayed cyclic orders.
\end{theorem}
\begin{proof}
Switching invariance reduces every unbalanced rim signing to the
representative used above. By \Cref{prop:boundary-matrix} and
\Cref{lem:smith-cokernel}, the group is $\Z_{d_1}\oplus\Z_{d_2}$,
where
\[
 d_1=\gcd(u_n,w_n+1),\qquad
 d_2=\frac{2(w_n+1)}{d_1}.
\]
For $n=2k+1$, \Cref{lem:unbalanced-gcd} gives $d_1=u_k+w_k$,
while \eqref{eq:odd-identities} gives
$2(w_n+1)=6(u_k+w_k)^2$. Therefore $d_2=6(u_k+w_k)$.
For $n=2k$, \Cref{lem:unbalanced-gcd} gives $d_1=2w_k$, while
\eqref{eq:even-identities} gives $2(w_n+1)=4w_k^2$.
Therefore $d_2=2w_k$. These are positive and satisfy $d_1\mid d_2$.
Finally, \Cref{prop:presentation} gives the $2n-2$ unit entries in
the Smith form of the full reduced Laplacian.
\end{proof}

\begin{proof}[Proof of \Cref{thm:mainresult}]
Every rim-sign product is either $+1$ or $-1$.
\Cref{prop:balanced} proves the two cases with product $+1$;
\Cref{thm:unbalanced} proves the two with product $-1$.
The hub is fixed throughout, and spoke signs do not affect the reduced
Laplacian. Thus the four cases apply to every signing of the graph.
\end{proof}

\subsection{Small examples}
The following table illustrates the formulas. The parameter $n$ is the
number of spokes, so each reduced Laplacian has size $2n\times2n$.
\begin{center}
\begin{tabular}{@{}ccc@{}}
\toprule
$n$&$\varepsilon=+1$&$\varepsilon=-1$\\
\midrule
2&$\Z_2\oplus\Z_6$&$\Z_4\oplus\Z_4$\\
3&$\Z_5\oplus\Z_{10}$&$\Z_3\oplus\Z_{18}$\\
4&$\Z_8\oplus\Z_{24}$&$\Z_{14}\oplus\Z_{14}$\\
5&$\Z_{19}\oplus\Z_{38}$&$\Z_{11}\oplus\Z_{66}$\\
\bottomrule
\end{tabular}
\end{center}
For instance, $u_1=1,w_1=2$ give the $n=2,3$ rows, and
$u_2=4,w_2=7$ give the $n=4,5$ rows. In particular, the $n=2$
case requires no exceptional formula.

    \section*{Acknowledgements}

We thank the Research Science Institute (RSI) and the Center for Excellence in Education (CEE) for supporting this research. We are grateful to our head mentor Dr.~Tanya Khovanova, our supervisors Prof.~David Jerison and Dr.~Johnathan Bloom, our tutor AnaMaria Perez, and our counselor Melody Chen for their guidance and assistance. This work was conducted at the Department of Mathematics, Massachusetts Institute of Technology (MIT). 

The first author was supported by PrincetoNow Education, a founding sponsor of RSI, for its generous support. The second author is employed by the MIT Department of Mathematics.

ChatGPT was used to aid the revision of the paper after it was written.

\bibliographystyle{plain}
\bibliography{References}

\end{document}